\documentclass[11pt]{article}
\usepackage[margin=1in]{geometry}
\usepackage[T1]{fontenc}
\usepackage{lmodern}
\usepackage{amsmath,amssymb,amsthm,mathtools}
\usepackage{enumitem}
\usepackage{booktabs}
\usepackage{array}
\usepackage{tikz}
\usepackage{microtype}
\usepackage{fancyhdr}
\usepackage[colorlinks=true,linkcolor=blue,citecolor=blue,urlcolor=blue]{hyperref}

\newtheorem{theorem}{Theorem}[section]
\newtheorem{lemma}[theorem]{Lemma}
\newtheorem{proposition}[theorem]{Proposition}
\newtheorem{corollary}[theorem]{Corollary}
\theoremstyle{remark}
\newtheorem{remark}[theorem]{Remark}

\newcommand{\FF}{\mathbb{F}}
\newcommand{\ZZ}{\mathbb{Z}}
\newcommand{\calJ}{\mathcal{J}}
\newcommand{\ind}{\mathbf{1}}
\newcommand{\dist}[1]{\left\|#1\right\|}

\title{}
\author{}
\date{}

\begin{document}

\begin{center}
{\LARGE\bfseries Minimally 1-tough graphs of minimum degree three}\\[1.1em]

Lian Luo and Baoyindureng Wu\footnote{Corresponding author.
Email: baoywu@163.com (B. Wu) }\\
\small  College of Mathematics and System Sciences, Xinjiang
University \\ \small  Urumqi, Xinjiang 830046, P.R.China \\
\end{center}

\begin{center}
\rule{\textwidth}{0.4pt}
\end{center}

\noindent\textbf{Abstract.} Kriesell conjectured that every minimally 1-tough graph has a vertex of degree two. We give a deterministic construction of counterexamples. For each prime \(q>10^{36}\), we construct a finite simple graph with toughness one, minimum degree three and vertex connectivity three. Deleting any edge lowers its toughness. 

\smallskip
\noindent\textbf{Keywords.} Minimally tough graphs; Kriesell's conjecture; minimum degree; tight cut; restricted sumset.

\begin{center}
\rule{\textwidth}{0.4pt}
\end{center}

\section{Introduction}

All graphs in this paper are finite, simple and undirected. Write \(c(G)\) for the number of connected components of a graph \(G\). Write \(\delta(G)\) and \(\kappa(G)\) for the minimum degree and vertex connectivity of \(G\), respectively. Chv\'atal \cite{chvatal} introduced toughness in the study of Hamiltonian cycles. For a noncomplete graph, its toughness is
\[
\tau(G)=\min_{\substack{S\subseteq V(G)\\ c(G-S)\ge 2}}\frac{|S|}{c(G-S)}.
\]
By convention, complete graphs have infinite toughness. 
A graph is $t$-tough if \(\tau(G)\ge t\). By the definition, for $t$-tough noncomplete graph $G$, $\kappa(G)\geq 2\tau(G)$. We call \(G\) \emph{minimally 1-tough} if \(\tau(G)=1\) and \(\tau(G-e)<1\) for every edge \(e\).

\vspace{2mm}\noindent{\bf Conjecture A.} (Kriesell \cite{Kaiser2003}) Every minimally 1-tough graph has a vertex of degree 2. 

\vspace{2mm} Katona, Kov\'{a}cs and Varga \cite{Katona2021} proved that recognizing minimally 
$t$-tough graphs is DP-complete for any positive rational number $t$.
Katona, Solt\'esz, Varga \cite{Katona2018} proved that every minimally 1-tough graph $G$ of order $n$, $\delta(G)\leq \frac n 3+1$, and every minimally 1-tough claw-free graph is a cycle. Ma, Hu, Yang \cite{Ma20252} proved that minimally 1-tough $2K_2$-free graphs is $C_4$ or $C_5$.
Conjecture A is confirmed to be true for minimally 1-tough graphs with independence number at most 3 by Cao, Chen and Zheng \cite{Cao2025}, minimally 1-tough $P_2\cup 3P_1$-free graphs by Cao and Chen \cite{Caos2026}. Katona and Varga \cite{Katona2023} proposed the following generalization.

\vspace{2mm}\noindent{\bf Conjecture B.} (The generalized Kriesell's conjecture \cite{Katona2023}) Every minimally $t$-tough graph has \(\delta(G)=\lceil 2t\rceil\).

\vspace{2mm}
Solt\'esz and Varga \cite{Katona2023} proved that Conjecture B holds for minimally $\frac 1 2 $‐tough, claw‐free graphs.
Ma, Hu and Yang \cite{Ma2023} confirmed it for minimally $\frac 3 2 $‐tough, claw‐free graphs.
Ma, Hu and Yang \cite{Ma20251} proved that $\delta(G)\leq \lceil\frac {10t-5} 3\rceil$ every minimally $t$-tough claw-free graph $G$ when $t\geq 2$.
For \(0<t\le1\), Cao, Chen and Zheng \cite{Cao2026} proved it for graphs with a simplicial vertex, and Gao, Chen and Zheng \cite{Gao2026} proved it for graphs with no induced \(K_1\cup K_{1,3}\). A vertex is \emph{simplicial} if its neighbours induce a complete graph.
Gao, Chen and Cao \cite{Gao2025} proved that every minimally $\frac 1 k$-tough graph with $k\geq 2$ whose matching number is at most 3 has minimum degree 1. Katona and Khan \cite{Katona2024} characterized the minimally $t$-tough chordal graphs for all $t\leq \frac 1 2$. 

However, Zheng and Sun \cite{zheng2024} found 4-regular counterexamples to Conjecture B with toughness \(1+1/(2k-1)\), where \(k\ge2\), which do not cover toughness exactly \(1\). More 4-regular and 6-regular counterexamples were discovered by Cheng, Li and Liu \cite{Cheng2026}.

\begin{theorem}\label{thm:main}
For every prime \(q>10^{36}\), there is a minimally 1-tough graph \(G_q\) with 
\begin{equation}
\delta(G_q)=3
\end{equation}
\end{theorem}

A vertex set \(S\) is a \emph{nontrivial tight cut} if \(c(G-S)=|S|\ge2\). A \emph{witness} for an edge \(e\) is a nonempty vertex set \(S\) such that
\begin{equation}
c(G-S)=|S|,\qquad c((G-e)-S)=|S|+1.
\label{eq:witness}
\end{equation}
Condition (2) is equivalent to \(c(G-S)=|S|\) and \(e\) being a bridge of \(G-S\). In particular, neither end of \(e\) belongs to \(S\). If \(\tau(G)=1\), then \(\tau(G-e)<1\) if and only if \(e\) has a witness. Sufficiency is immediate. For necessity, we follow the argument in \cite[Claim 2.1]{Katona2018}: the original graph has no bridge, and deleting one edge increases the number of components by at most one. This definition allows singleton witnesses, which we shall rule out for our graphs.

\begin{theorem}[Structure theorem]\label{thm:structure}
The construction in Theorem~\ref{thm:main} satisfies \(\kappa(G_q)=3\). The graph has a unique nontrivial tight cut \(T\) of minimum cardinality, and \(|T|=q+2\). Every edge \(e\) has a unique witness \(W_e\) of minimum cardinality, and
\begin{equation}
\tau(G_q-e)=\frac{|W_e|}{|W_e|+1}
\ge \frac{q+2}{q+3}.
\label{eq:exact-toughness}
\end{equation}
Equality holds precisely when \(e\) is an edge of \(G_q-T\). Here and throughout, minimum cardinality means the fewest vertices among all candidates, not minimality under inclusion.
\end{theorem}

\paragraph{Outline of the proof.}
Start with an independent set of \(t\) vertices, called hubs, and \(t\) disjoint paths. Deleting all hubs leaves exactly \(t\) components, in which every path edge is a bridge. To give each path vertex degree \(3\), join each endpoint to two hubs and each internal vertex to one hub. The difficulty is that these new edges must prevent vertex deletions from creating too many components, yet each new edge must have a witness. Writing down the hub neighbours of the internal vertices in order turns the first requirement into an expansion bound for arbitrary sets of letters and the second into exact equalities for certain designated sets.

Section~2 states the finite-word lemma. Sections~3 establish the graph-theoretic part of the argument assuming this lemma. Sections~4 construct the words, completing the proof of Theorem~\ref{thm:main}. Section~5 analyse the cases of equality in the counting bounds and prove Theorem~\ref{thm:structure}. 

\section{Endpoint incidences and the finite-word lemma}

Fix a prime \(q>10^{36}\). Write \(q=40p+r\) with \(0\le r<40\). Note that \(p\) need not be prime. Set
\[
n=4p,\qquad m=q-n+2,\qquad t=n+m=q+2,\qquad I=\FF_q.
\]
Represent residues modulo \(q\) by \(0,\dots,q-1\). For an integer \(u\) and a positive integer \(a\), write \([u]_a\) for the least nonnegative residue of \(u\) modulo \(a\), and put
\[
\dist{u}=\min\{[u]_q,[-u]_q\}.
\]
Circular distance will always mean \(\dist{u-v}\). Take two disjoint sets
\[
X=\{0,1,2,3\}\times\ZZ_p,\qquad
Y=\FF_q\setminus\{10j:0\le j<n-2\}.
\]
Put \(T=X\cup Y\). Then \(|X|=n\), \(|Y|=m\) and \(|T|=t\). Although \(I\) and \(Y\) use the same residue coordinates, their roles differ: \(I\) indexes paths, whereas \(Y\) is the alphabet. The \(n-2\) excluded letters have pairwise circular distance at least \(10\).

Let \(h=\lfloor p/80\rfloor\). Write \(i\in I\) as \(i=ap+b\) with \(0\le b<p\). Then \(0\le a\le40\), and \(b<r\) if \(a=40\). Assign to label \(i\) the four-element set
\[
E_i=\{(j,[b+a(h+j)]_p):0\le j\le3\}\subseteq X.
\]
For \(x\in X\) and \(Z\subseteq X\), write \(D(x)=\{i\in I:x\in E_i\}\), \(d_x=|D(x)|\) and \(D(Z)=\bigcup_{x\in Z}D(x)\). In particular, \(D(\emptyset)=\emptyset\).

\begin{lemma}\label{lem:endpoint}
Each \(d_x\) is either \(40\) or \(41\). If \(x\ne x'\), then \(|D(x)\cap D(x')|\le1\). Any two distinct labels in the same \(D(x)\) have circular distance greater than \(p/3\). Moreover,
\begin{equation}
|D(Z)|\ge \max\left\{10|Z|,\;40|Z|-\binom{|Z|}{2}\right\}.
\label{eq:endpoint-bound}
\end{equation}
\end{lemma}

\begin{proof}
Fix \(x=(j,u)\) and put \(g=h+j\). In layer \(a\), the only possible remainder is \(b_a=[u-ag]_p\). The first \(40\) layers are complete, and the last layer contributes at most one additional label. Two distinct vertices with the same first coordinate cannot belong to the same \(E_i\). If two vertices with different first coordinates shared two labels, subtracting the congruences for the two layers would give
\[
p\mid (a-a')(j-j').
\]
The absolute value of the product is at most \(120<p\), so \(a=a'\) and then \(b=b'\), a contradiction. Each label is counted by at most four members of \(Z\). Counting incidences gives the first bound in \eqref{eq:endpoint-bound}, and the first two terms of inclusion--exclusion give the second.
\end{proof}

The gap between labels in successive layers is at least \(p-g\). If the last label lies in layer \(39\), the gap back to layer \(0\) is
$p+r+u-b_{39}\ge r+39g$.
If there is also a label in layer \(40\), then \(b_{40}<r\) and \(b_{40}+40g<p\), so \(u=b_{40}+40g\) and the gap back to the first layer is \(r+40g\). All these gaps exceed \(p/3\), as required.

\vspace{2mm} We refer to the book \cite{Lothaire1997} for the theroy of words.
For a family \((w_i)_{i\in I}\) of finite words over \(Y\), let \(w_i(s)\) denote the letter in position \(s\). A pair of consecutive positions \emph{hits} a set \(L\subseteq Y\) if both letters belong to \(L\). Put
\[
A(L)=\{i\in I:\exists\,s<|w_i|,\;w_i(s),w_i(s+1)\in L\}.
\]
We regard adjacent pairs of letters as unordered. The number of occurrences of a pair counts all adjacent positions across the entire family. In contrast, \(|A(L)|\) counts distinct labels: even if a word hits the set several times, it contributes only one label. 

\begin{lemma}\label{lem:words}
For the endpoint data above, there exists a family \((w_i)_{i\in I}\) of finite words, each of length at least two, with the following properties.

\begin{enumerate}[label=(\textbf{W\arabic*}),leftmargin=2.7em,itemsep=0.35em]
\item Consecutive letters are distinct. Every position belongs to exactly one adjacent unordered pair that occurs only once in the entire family. We call such a pair a \emph{private pair}.
\item For every \(x\in X\) and every \(i\in D(x)\), there is a \(d_x\)-element set \(L_{x,i}\subseteq Y\) such that
\begin{equation}
A(L_{x,i})=D(x)\setminus\{i\}.
\label{eq:designated}
\end{equation}
\item Let \(\ell=|L|\ge1\). Unless \(L\) is one of the designated \(41\)-element sets, we have
\begin{equation}
|A(L)|\ge
\begin{cases}
\ell-1, & 1\le \ell\le40,\\
5\ell/4, & 41\le \ell\le m/2,\\
\ell+n, & m/2<\ell\le m-2,\\
q, & m-1\le \ell\le m.
\end{cases}
\label{eq:expansion}
\end{equation}
\end{enumerate}
\end{lemma}

For each exceptional \(41\)-element set, \eqref{eq:designated} gives \(|A(L)|=40\). Thus every set with \(1\le\ell\le41\) still satisfies \(|A(L)|\ge\ell-1\). The exception is necessary because some hubs incident with the last layer have exactly \(41\) labels.

For example, consider just the two words \(w_1=abcd\) and \(w_2=ebcf\). They satisfy ({\bf W1}): the pairs \(\{a,b\},\{c,d\},\{e,b\},\{c,f\}\) are private, whereas \(\{b,c\}\) occurs twice. Although two pairs of positions in the first word hit \(\{a,b,c\}\), we have only \(A(\{a,b,c\})=\{1,2\}\).

The three conditions play different roles. On each ordinary path defined in the next section, ({\bf W1}) pairs every internal vertex with a neighbouring internal vertex. Deleting the hub edge of the first vertex eliminates the unique hit on this pair of letters. Condition ({\bf W2}) deals with the endpoints of ordinary paths. Equality of the label sets in \eqref{eq:designated}, not just equality of their sizes, is essential: after the specified endpoint edge is deleted, the paths activated by endpoints must be exactly those activated by internal vertices. Condition ({\bf W3}) bounds the sum of the contributions of the paths to the component count after vertex deletions.

\section{From finite words to tough graphs}

For now, assume that a family of words satisfying Lemma~\ref{lem:words} is given. We construct \(G=G_q\) as follows. Let \(T\) be an independent set. Outside \(T\), take \(t\) pairwise vertex-disjoint paths. We add only the edges specified below, each joining a hub to a path vertex. We call these \emph{hub edges}. We say that a path or segment \emph{meets} a hub if it contains a neighbour of that hub, and that it meets a set of hubs if it meets at least one of them.

\paragraph{Ordinary paths.}
For each \(i\in I\), take a path \(P_i\) with \(|w_i|\) internal vertices. Partition \(E_i\) into two pairs and join the two vertices of each pair to the corresponding endpoint. The internal vertex in position \(s\) has just one hub neighbour, namely \(w_i(s)\in Y\).

\paragraph{Special paths.}
Choose two disjoint four-element subsets \(B_1,B_2\) of \(Y\). For \(j=1,2\), partition \(B_j\) into two pairs and join each pair to its respective endpoint of \(Q_j\). List the letters of \(Y\setminus B_j\) in any order, writing each letter twice in succession. Use this list, in order, as the hub neighbours of the internal vertices of \(Q_j\). Thus each \(y\in Y\) is adjacent on \(Q_j\) either to a single endpoint or to exactly two consecutive internal vertices.

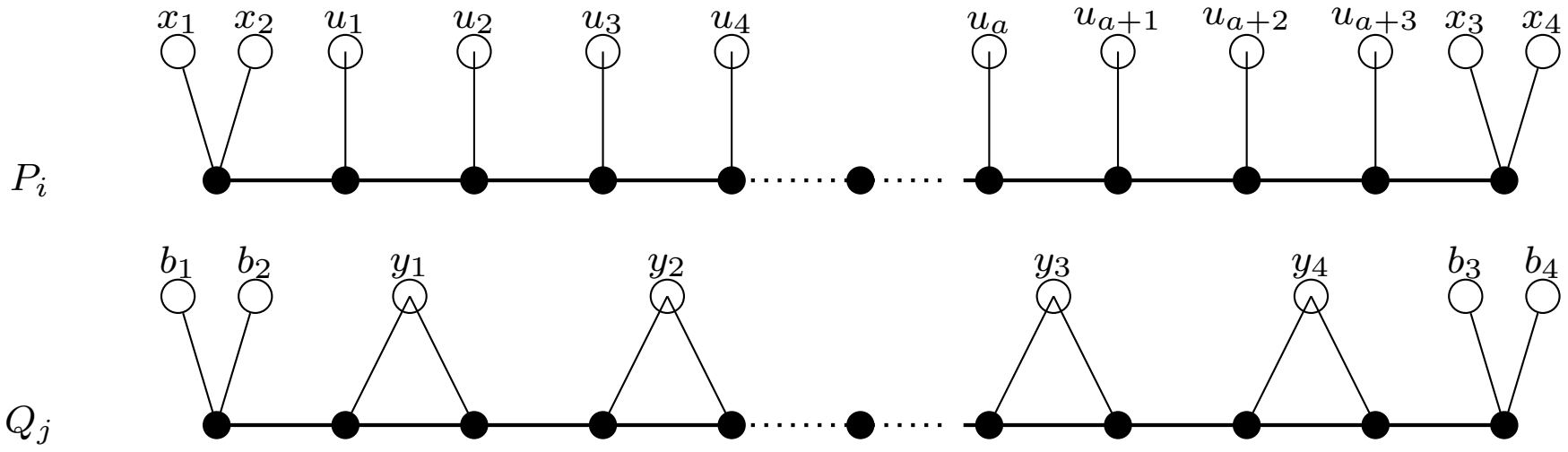
\begin{figure}[htbp]
\centering
\begin{tikzpicture}[x=0.95cm,y=0.95cm,every node/.append style={font=\scriptsize}]
\tikzset{
  hub/.style={circle,draw=black,fill=white,inner sep=1.2pt,minimum size=7pt},
  pv/.style={circle,draw=black,fill=black,inner sep=0pt,minimum size=5.5pt}
}
\draw[thick] (1,0)--(5,0);
\draw[thick,dotted] (5.15,0)--(6.65,0);
\draw[thick] (6.8,0)--(11,0);
\foreach \x in {1,2,3,4,5,7,8,9,10,11} \node[pv] at (\x,0) {};
\node[pv] at (6,0) {};
\node at (-0.45,0) {\(P_i\)};
\node[hub] (x1) at (0.7,1) {}; \node[above] at (x1) {\(x_1\)};
\node[hub] (x2) at (1.3,1) {}; \node[above] at (x2) {\(x_2\)};
\draw (x1)--(1,0); \draw (x2)--(1,0);
\foreach \x/\lab in {2/u_1,3/u_2,4/u_3,5/u_4,7/u_a,8/u_{a+1},9/u_{a+2},10/u_{a+3}} {
  \node[hub] (h) at (\x,1) {}; \node[above] at (h) {\(\lab\)}; \draw (\x,1)--(\x,0);
}
\node[hub] (x3) at (10.7,1) {}; \node[above] at (x3) {\(x_3\)};
\node[hub] (x4) at (11.3,1) {}; \node[above] at (x4) {\(x_4\)};
\draw (x3)--(11,0); \draw (x4)--(11,0);
\draw[thick] (1,-1.9)--(5,-1.9);
\draw[thick,dotted] (5.15,-1.9)--(6.65,-1.9);
\draw[thick] (6.8,-1.9)--(11,-1.9);
\foreach \x in {1,2,3,4,5,7,8,9,10,11} \node[pv] at (\x,-1.9) {};
\node[pv] at (6,-1.9) {};
\node at (-0.45,-1.9) {\(Q_j\)};
\node[hub] (b1) at (0.7,-0.9) {}; \node[above] at (b1) {\(b_1\)};
\node[hub] (b2) at (1.3,-0.9) {}; \node[above] at (b2) {\(b_2\)};
\draw (b1)--(1,-1.9); \draw (b2)--(1,-1.9);
\foreach \x/\lab in {2.5/y_1,4.5/y_2,7.5/y_3,9.5/y_4} {
  \node[hub] (h) at (\x,-0.9) {}; \node[above] at (h) {\(\lab\)};
}
\draw (2.5,-0.9)--(2,-1.9); \draw (2.5,-0.9)--(3,-1.9);
\draw (4.5,-0.9)--(4,-1.9); \draw (4.5,-0.9)--(5,-1.9);
\draw (7.5,-0.9)--(7,-1.9); \draw (7.5,-0.9)--(8,-1.9);
\draw (9.5,-0.9)--(9,-1.9); \draw (9.5,-0.9)--(10,-1.9);
\node[hub] (b3) at (10.7,-0.9) {}; \node[above] at (b3) {\(b_3\)};
\node[hub] (b4) at (11.3,-0.9) {}; \node[above] at (b4) {\(b_4\)};
\draw (b3)--(11,-1.9); \draw (b4)--(11,-1.9);
\end{tikzpicture}
\caption{Local adjacencies on an ordinary path and a special path. Open circles denote hubs; filled circles denote path vertices.}
\label{fig:paths}
\end{figure}

In Figure~\ref{fig:paths}, \(x_1,\dots,x_4\) and \(b_1,\dots,b_4\) list the elements of \(E_i\) and \(B_j\), respectively. In the upper diagram, \(u_s\) abbreviates \(w_i(s)\). In the lower diagram, \(y_1,\dots,y_4\) are four distinct letters, each repeated twice. The middle of each path is omitted.

Every path vertex has degree exactly \(3\). Each \(x\in X\) has degree \(d_x\ge40\). Since \(B_1\cap B_2=\emptyset\), each \(y\in Y\) has at least three neighbours on the two special paths alone. The graph is simple. It is connected because each special path meets every hub in \(Y\), every ordinary path meets \(Y\), and every \(x\) has a neighbour. Deleting \(T\) leaves exactly \(t=|T|\) paths. Hence
\[
\delta(G)=3,\qquad c(G-T)=|T|,\qquad \tau(G)\le1.
\]

\vspace{3mm}
Fix \(\emptyset\ne S\subseteq V(G)\) and write
\[
U=T\setminus S,\qquad L=U\cap Y,\qquad Z=U\cap X,\qquad
\ell=|L|,\qquad z=|Z|.
\]
Partition \(U\) according to membership in the same connected component of \(G-S\). Denote the number of parts by \(b_{\mathrm{all}}\). We do not assume that the surviving hubs remain connected to one another.

For each original path \(P\), put \(R_P=V(P)\cap S\) and call the components of \(P-R_P\) \emph{segments}. A segment is \emph{attached} if it has a neighbour in \(U\) and \emph{free} otherwise. Let \(h_P\) count the deleted endpoints and \(j_P\) the path edges whose ends are both deleted. Write \(d_P,f_P\) for the numbers of attached and free segments, respectively. Define \(a(P)=1+|R_P|-f_P\).

\begin{lemma}\label{lem:counting}
With the sum taken over all \(t\) paths, we have
\begin{equation}
a(P)=h_P+j_P+d_P,\qquad
c(G-S)-|S|=\ell+z+b_{\mathrm{all}}-\sum_P a(P).
\label{eq:count-path}
\end{equation}
\end{lemma}

\begin{proof}
Exactly \(2|R_P|-h_P-j_P\) edges of \(P\) disappear: summing the path degrees of the deleted vertices counts each edge with both ends deleted twice. The remaining graph is a forest. Subtracting its number of edges from its number of vertices gives
\[
d_P+f_P=1+|R_P|-h_P-j_P.
\]
This holds even if the entire path is deleted.

Each free segment forms a component on its own. The remaining components correspond bijectively to the parts of \(U\). Thus
\[
c(G-S)=b_{\mathrm{all}}+\sum_P f_P.
\]
Substituting \(|S|=t-|U|+\sum_P|R_P|\) yields the second identity.
\end{proof}

If \(\ell=0\), each path whose label belongs to \(D(Z)\) either loses an endpoint or has an attached segment. By \eqref{eq:endpoint-bound},
\[
\sum_P a(P)\ge10z\ge z+b_{\mathrm{all}}.
\]
This proves the required bound in this case.

Henceforth assume \(\ell>0\). Let \(b\) be the number of parts meeting \(L\), and let \(Z_0\) be the union of the remaining parts. Put \(z_0=|Z_0|\). Then \(b\ge1\) and \(b_{\mathrm{all}}\le b+z_0\).

\begin{lemma}\label{lem:special-paths}
The two special paths satisfy
\begin{equation}
a(Q_1)+a(Q_2)\ge2b-\left\lfloor\frac b2\right\rfloor\ge b+1.
\label{eq:special-bound}
\end{equation}
If \(b\ge2\) and \(L\setminus(B_1\cup B_2)\ne\emptyset\), the lower bound improves to \(b+2\).
\end{lemma}

\begin{proof}
Fix \(Q_j\). From each part containing a letter \(y\in L\setminus B_j\), choose one such \(y\). If both consecutive internal vertices adjacent to \(y\) are deleted, count their edge towards \(j_{Q_j}\). Otherwise, count the attached segment containing a surviving vertex of the pair. Distinct parts cannot select the same edge. Nor can they select the same segment, since that would connect them.

Let \(b_j\) count the remaining parts that contain letters. All their letters belong to \(B_j\). Choose one letter from each such part. Count the corresponding endpoint if it is deleted, and otherwise count the attached segment containing it. The only object two parts can count in common is a deleted endpoint, and at most two parts can share one endpoint. Thus \(a(Q_j)\ge b-\lfloor b_j/2\rfloor\). Since \(B_1,B_2\) are disjoint, \(b_1+b_2\le b\), proving \eqref{eq:special-bound}.

For \(b\ge3\), \eqref{eq:special-bound} already gives \(b+2\). If \(b=2\) and one part contains a letter outside \(B_1\cup B_2\), then \(b_1+b_2\le1\), so there is no double counting on either path.
\end{proof}

\begin{lemma}\label{lem:ordinary-paths}
Put \(J=A(L)\cup D(Z)\). Then
\begin{equation}
\sum_{i\in I}a(P_i)\ge M,\qquad
M=\max\{|A(L)|+10z_0,\;|J|\}.
\label{eq:ordinary-bound}
\end{equation}
\end{lemma}

\begin{proof}
For each \(i\in A(L)\), choose two consecutive positions that hit \(L\). If both vertices are deleted, count the internal edge between them; otherwise count a segment adjacent to \(L\). For each \(i\in D(Z_0)\), count a deleted endpoint or a segment adjacent to \(Z_0\). Even on the same path these two counts cannot overlap, since no segment can be adjacent to both \(L\) and \(Z_0\). The sum is therefore at least \(|A(L)|+|D(Z_0)|\), which gives the first bound by \eqref{eq:endpoint-bound}. On the other hand, the path of each label in \(J\) contributes at least one, giving the second bound. Taking a union rather than adding the two sizes allows a single segment to be adjacent to both \(L\) and \(Z\setminus Z_0\).
\end{proof}

\begin{proposition}\label{prop:tough}
The graph \(G\) constructed from the words of Lemma~\ref{lem:words} satisfies \(\tau(G)=1\).
\end{proposition}

\begin{proof}
It remains to consider \(\ell>0\). By \eqref{eq:count-path}--\eqref{eq:ordinary-bound}, we have
\[
c(G-S)-|S|\le \ell+z+b+z_0-(b+1)-M.
\]
Thus the following inequality suffices to prove \(c(G-S)\le|S|\):
\begin{equation}
M\ge \ell-1+z+z_0.
\label{eq:case-ineq}
\end{equation}

\noindent\emph{\bf Case 1: \(1\le\ell\le41\).}
If \(z=0\) or \(z=z_0=1\), the result follows from \(|A(L)|\ge\ell-1\) and the first term in \eqref{eq:ordinary-bound}. Suppose \(z=1\), \(z_0=0\), and write \(Z=\{x\}\). We need only show \(|J|\ge\ell\). For \(\ell\le40\) this follows from \(d_x\ge40\). For \(\ell=41\), \eqref{eq:expansion} leaves only the exceptional case \(L=L_{x',j}\). If \(x=x'\), then \eqref{eq:designated} gives \(J=D(x)\), with exactly \(41\) labels. If \(x\ne x'\), the two label sets intersect in at most one element, so \(|J|\ge40+40-1=79\).

If \(2\le z\le5\), then \(40z-\binom z2>40+2z\); if \(z\ge6\), then \(10z>40+2z\). In either case, \eqref{eq:endpoint-bound} gives strict inequality in \eqref{eq:case-ineq}.

\noindent\emph{\bf Case 2: \(42\le\ell\le m/2\).}
If \(z\le\ell/8\), then \(|A(L)|\ge5\ell/4\ge\ell+2z\). If \(z>\ell/8\), then \(|D(Z)|\ge10z>\ell+2z\). Thus \eqref{eq:case-ineq} holds strictly.

\noindent\emph{\bf Case 3: \(m/2<\ell\le m-2\).}
By \eqref{eq:expansion}, \(M\ge\ell+n+10z_0>\ell-1+z+z_0\).

\noindent\emph{\bf Case 4: \(\ell=m-1\) or \(m\).}
Now \(|A(L)|=q=m+n-2\). Hence
\[
M-(\ell-1+z+z_0)\ge m-\ell+n-z+9z_0-1.
\]
This proves \eqref{eq:case-ineq} unless all hubs survive and \(z_0=0\). In this exceptional case, if \(b\ge2\), the stronger bound in Lemma~\ref{lem:special-paths} supplies the missing unit. If \(b=1\), all hubs lie in the same component and every surviving path vertex has a surviving hub neighbour, so \(c(G-S)=1\le|S|\).

We have proved the toughness inequality for every nonempty \(S\). Together with \(c(G-T)=|T|\), this gives \(\tau(G)=1\).
\end{proof}


If \(e\) is an edge of a path, put \(W_e=T\). Then \eqref{eq:witness} holds. For hub edges, we use one method for all three cases.
Given a nonempty proper subset \(U\subset T\), mark every path vertex that is still adjacent to \(U\) in \(G-e\). A path is \emph{active} if it has a marked endpoint or two consecutive marked positions. All other paths are \emph{inactive}. Note that here we delete the edge before marking vertices.

\begin{lemma}\label{lem:witness}
Let \(e=uv\), where \(u\in U\) and \(v\) is a path vertex. Suppose that exactly \(|U|\) paths are active, that these paths together with \(U\) induce a connected subgraph, and that \(v\) is unmarked and lies on an inactive path. Then the following set is a witness for \(e\):
\begin{equation}
W_e=(T\setminus U)\cup\{s:s\text{ is a marked vertex on an inactive path}\}.
\label{eq:witness-set}
\end{equation}
\end{lemma}

\begin{proof}
The marked vertices on inactive paths are pairwise nonadjacent internal vertices. If we delete \(v_0\) such vertices in total, the inactive paths leave exactly \(t-|U|+v_0\) free segments. The active paths and \(U\) form one additional component. Thus
\[
c((G-e)-W_e)=1+t-|U|+v_0=|W_e|+1.
\]
Restoring \(e\) merges the free segment containing \(v\) with the component containing \(u\), and makes no other change to the components. Hence \(c(G-W_e)=|W_e|\).
\end{proof}

\begin{proposition}\label{prop:hub-witness}
Every hub edge has a witness. Table~\ref{tab:witness} gives the choices of \(U\) in \eqref{eq:witness-set}. In the second row, \(y'\) is the letter at the position paired with the internal vertex by (W1).
\end{proposition}

\begin{table}[htbp]
\centering
\caption{Active paths after deletion of a hub edge}
\label{tab:witness}
\begin{tabular}{@{}p{4.4cm}p{3.2cm}p{4.2cm}p{3.0cm}@{}}
\toprule
Path vertex of the deleted edge & Surviving hubs \(U\) & Labels of active ordinary paths & Active special paths\\
\midrule
Vertex of \(Q_j\) joined to \(y\) & \(\{y\}\) & \(\emptyset\) & \(Q_{3-j}\)\\
Internal vertex of \(P_i\) joined to \(y\) & \(\{y,y'\}\) & \(\emptyset\) & \(Q_1,Q_2\)\\
Endpoint of \(P_i\) joined to \(x\) & \(\{x\}\cup L_{x,i}\) & \(D(x)\setminus\{i\}\) & \(Q_1,Q_2\)\\
\bottomrule
\end{tabular}
\end{table}

\begin{proof}
In the first row, deleting the edge leaves at most one marked internal vertex and no marked endpoint on the special path in question. No ordinary path has two consecutive equal letters, so only the other special path is active.

In the second row, consecutive letters are distinct. Thus the only adjacent pair that can hit \(\{y,y'\}\) on an ordinary path is this private pair. It occurs just once, and deleting the specified hub edge eliminates that hit. Both special paths meet both letters, so exactly two paths are active.

In the third row, the four vertices of \(E_i\) are distinct. After the deletion, the ordinary paths activated by marked endpoints have label set exactly \(D(x)\setminus\{i\}\). By \eqref{eq:designated}, those activated by consecutive marked internal vertices have exactly the same label set. Each of these paths meets both \(x\) and \(L_{x,i}\), and each special path connects all of \(L_{x,i}\). The number of active paths is \((d_x-1)+2=d_x+1=|U|\).

In all three rows, the specified path vertex is unmarked after the edge deletion and its path is inactive. Lemma~\ref{lem:witness} applies.
\end{proof}

By Propositions~\ref{prop:tough} and~\ref{prop:hub-witness}, the proof of Theorem~\ref{thm:main} now reduces to constructing the family of words in Lemma~\ref{lem:words}. The next two sections concern only finite sets and arrangements of letters; they use no properties of the graph we seek to construct.

\section{The construction of the words and proof of Theorem 1.1}

Fix the integers
\[
H=10^{11},\qquad B=3\cdot10^{10},\qquad K=H/10.
\]
An unordered pair of distinct letters is a \emph{distant pair} if its circular distance exceeds \(H\). Its \emph{label} is the sum of the two letters modulo \(q\). Among the pairs at distance at most \(H\), we first select some \emph{prescribed pairs} and call the rest \emph{connector pairs}. The construction has three steps. We assign labels to prescribed pairs, place each connector pair between two distant pairs, and finally concatenate the resulting short blocks within each label. The distant and prescribed pairs will be precisely the private pairs.


\begin{lemma}\label{lem:cliques}
For each \((x,i)\) with \(x\in X\) and \(i\in D(x)\), we can choose a \(d_x\)-element set \(L_{x,i}\subseteq Y\), take all its two-element subsets as prescribed pairs, and label these pairs so that the following properties hold.
\begin{enumerate}[label=(\roman*),leftmargin=2.2em]
\item Each \(L_{x,i}\) lies in a circular interval of length \(B\). The graph \(F\) of prescribed pairs satisfies \(\Delta(F)\le16000\). Every edge belongs to exactly one designated clique, and every clique of order at least two in \(F\) lies in a designated clique.
\item The set of labels used inside \(L_{x,i}\) is \(D(x)\setminus\{i\}\). Each of its \(s\)-element subsets, for \(s\ge2\), uses exactly \(s-1\) labels internally. No label is assigned to more than \(6400\) prescribed pairs.
\item If \(y\in L_{x,i}\) and \(j\in D(x)\setminus\{i\}\), then \(\dist{2y-j}>4H\).
\end{enumerate}
\end{lemma}

\begin{proof}
Choose the cliques one at a time in any fixed order. Here the length of an interval is the number of integers it contains. There are \(\sum_x d_x=4q\) cliques in total. At each step, first exclude letters that already belong to \(400\) cliques. There are at most \(4q\cdot41/400=0.41q\) such letters. Next exclude letters violating (iii). Since doubling is a bijection of \(\FF_q\), this eliminates at most \(40(8H+1)\) more letters. As \(m\ge0.9q\), more than \(0.48q\) letters remain available. Averaging over all circular intervals of length \(B\), we find one containing at least \(0.48B\) available letters.

Choose the vertices of the new clique one by one in this interval, requiring their pairwise graph distances in \(F\) to exceed two before the new clique is added. Each vertex belongs to at most \(400\) cliques and gains at most \(40\) neighbours from each, so \(\Delta(F)\le16000\) throughout. When at most \(40\) vertices have been chosen, their closed neighbourhoods of radius two together exclude at most
\[
40(1+16000^2)=10240000040<0.48B
\]
vertices. Thus we can complete this step. No new edge duplicates an old one, and no new triangle can have its third vertex outside the new clique: otherwise the ends of a new edge would already have had a common neighbour. By induction, every triangle lies in a designated clique. For any clique of order at least three, fix an edge and consider the triangles it forms with the other vertices in turn. Since the edge belongs to a unique designated clique, that clique contains all the vertices in question.

Order the letters of the chosen clique as \(v_1,\dots,v_{d_x}\) and the elements of \(D(x)\setminus\{i\}\) as \(j_1,\dots,j_{d_x-1}\). Give the pair \(v_av_b\) with \(a<b\) the label \(j_a\). In any nonempty subset, each vertex except the one of largest index contributes exactly one distinct label. Each label belongs to four sets \(D(x)\). For each such \(x\), at most \(40\) cliques use that label, and in each clique it labels at most \(40\) edges. Its total multiplicity is therefore at most \(4\cdot40\cdot40=6400\).
\end{proof}


Every connector pair has a unique representation \(\{u,u+d\}\) with \(1\le d\le H\), where addition takes place in \(\FF_q\). For a given \(d\) and each \(1\le k\le20H\), put
\begin{equation}
s=s(d,k)=(4H+1)(20H(d-1)+k).
\end{equation}
Call \(k\) \emph{admissible} if both \(u+2s\) and \(u+2s-d\) belong to \(Y\). For each admissible value, assign to label \(i=2(u+s)\) the four-letter block
\begin{equation}
(u+2s,\;u,\;u+d,\;u+2s-d).
\label{eq:block}
\end{equation}
We use every admissible \(k\). Since \(s-d>3H\) and \(s\le(4H+1)20H^2<81H^3<q/10\), the first two letters and the last two letters form distinct distant pairs, both with sum \(i\). The middle two letters form the given connector pair.

\begin{lemma}\label{lem:connector-placement}
Formula \eqref{eq:block} places each connector pair under at least \(8H\) distinct labels, and no distant pair is used twice.
\end{lemma}

\begin{proof}
Fix \(u,d\) and take the least nonnegative representative of \(u\). As \(k\) increases, each of the two outer letters to be tested increases in steps of \(8H+2\) and wraps around at most once on reduction modulo \(q\). Since the step is congruent to \(2\) modulo \(10\), at most one of any five consecutive values without a wrap is a multiple of \(10\). Counting separately on at most two intervals, we find that each outer letter fails to belong to \(Y\) at most \(4H+2\) times. Thus at least
\[
20H-2(4H+2)\ge8H
\]
values of \(k\) are admissible. The corresponding values of \(s\) are distinct and less than \(q/10\), so the labels are distinct.

Fix a label \(i\) and put \(c=i/2\in\FF_q\) and \(N=(q-1)/2\). Every pair of distinct elements with sum \(i\) has a unique representation
\[
M_a=\{c-a,c+a\},\qquad 1\le a\le N.
\]
Call \(a\) the \emph{radius} and give \(c-a\) and \(c+a\) the negative and positive signs, respectively. The pairs \(M_a\) are disjoint. Since \(\|2a\|=\min\{2a,q-2a\}\), the pair \(M_a\) is distant if and only if both letters belong to \(Y\) and
\[
a\in\calJ=[H/2+1,\;N-H/2].
\]
We can rewrite \eqref{eq:block} as
\[
(c+s,\;c-s,\;c-(s-d),\;c+(s-d)),
\]
with radii \(s\) and \(s-d\). Given \(i,d,k\), the first letter \(u=c-s\) of the middle connector pair is uniquely determined. Distinct pairs \((d,k)\) give values of \(s\) differing by at least \(4H+1\). Hence the intervals \([s-d,s]\) are separated by more than \(3H\). This rules out reuse within a label. Different labels cannot share a distant pair because its sum is unique.
\end{proof}


\begin{lemma}\label{lem:concatenate}
For each label \(i\), all its blocks can be concatenated into one word so that every junction between consecutive blocks is a connector pair.
\end{lemma}

\begin{proof}
Retain \(c,N,\calJ\) from Lemma~\ref{lem:connector-placement}. Make each distant pair \(M_a\) not used in \eqref{eq:block} into a two-letter ordinary block that may be oriented either way. Its first and last signs are opposite. There are also two kinds of special blocks: the four-letter blocks in \eqref{eq:block} and the two-letter blocks formed by prescribed pairs labelled \(i\).

The first and last signs of a four-letter block are both positive. For a prescribed pair, Lemma~\ref{lem:cliques}(iii) gives \(\dist{2y-i}>4H\) for each letter \(y\). Hence \(y\ne c\), and its radius lies strictly between \(2H\) and \(q/2-2H\), in particular in \(\calJ\). If the letters had opposite signs, both the sum of their radii and its absolute difference from \(q\) would exceed \(4H\), contradicting the fact that their circular distance is less than \(B\). Thus the first and last signs of every special block agree, and its first and last radii differ by at most \(H\).

\paragraph{Partition into bins.}
In the natural order, divide \(\calJ\) into consecutive intervals of length \(K\), merging any final interval of length less than \(K\) with the preceding interval. Each bin has length between \(K\) and \(2K\). Assign an ordinary block to the bin containing its radius. Assign a special block to the bin containing the floor of the mean of its first and last radii. Both radii are then within \(H/2+1\) of the assigned position.

In a bin of length \(v\), at most \(2\lceil v/10\rceil\) radii are lost because \(c-a\) or \(c+a\) is not a letter: the excluded letters are spaced at least \(10\) apart. By the separation of the intervals in Lemma~\ref{lem:connector-placement}, a bin meets the radius interval of at most one four-letter block, costing at most two further radii. Each bin therefore contains at least
\[
v-2\left\lceil\frac v{10}\right\rceil-2>0.79K
\]
ordinary blocks and at most \(6400+1=6401\) special blocks.

\paragraph{Arranging the signs.}
Require the two signs at every junction to agree. Choose either initial sign for the first bin, and start each subsequent bin with the final sign of the preceding bin. In each bin, first arrange the special blocks in any order. Before each special block, insert one or two slots for ordinary blocks, according to whether the current sign must change or stay the same. An ordinary block reverses the sign and a special block preserves it. We can therefore always match the current sign to the first sign of the next special block. Put all remaining ordinary slots at the end of the bin. Since \(0.79K>2\cdot6401\), every bin begins and ends with an ordinary slot, and no two special blocks are consecutive.

\paragraph{Arranging the letters.}
Fill the ordinary slots in each bin bijectively with its ordinary blocks in any order, orienting them according to the required signs. Whatever the filling, the circular distance between the letters at each junction is less than \(H\). Indeed, for letters of the same sign it suffices to bound the difference of their radii. Two consecutive ordinary blocks lie in the same or adjacent bins, giving a bound of \(4K\). A special block meets only ordinary blocks in its own bin, giving a bound of \(H/2+1+2K\).

Call a junction \emph{bad} if its letters coincide or form a prescribed pair. For each letter, at most
\[
D^*=1+\Delta(F)\le16001
\]
letters are forbidden at a junction. Choose a bad junction. At least one side is an ordinary slot; call it \(j\). We seek another ordinary slot \(k\) in the same bin so that we can exchange the two blocks, reorienting them as required by their new slots. Exclude the following candidates.
\begin{enumerate}[label=(\alph*)]
\item Exclude \(j\) itself, slots immediately next to \(j\), and slots immediately next to any special block. This excludes at most \(3+2\cdot6401\) slots.
\item Exclude candidates whose blocks would be incompatible with a neighbour of \(j\) after moving to \(j\). Ordinary blocks have pairwise disjoint letter sets, so each side excludes at most \(D^*\) candidates, at most \(2D^*\) in total.
\item Exclude candidates for which the block originally in \(j\) would be incompatible with a new neighbour at \(k\). By (a), any neighbours of \(k\) are ordinary blocks. Together the two letters of the original block forbid at most \(2D^*\) letters. Each forbidden letter occurs in at most one ordinary block, and each such block borders at most two candidate slots. This excludes at most \(4D^*\) further candidates.
\end{enumerate}
Since
\[
3+2\cdot6401+6D^*\le108811<0.79K,
\]
a suitable \(k\) exists. The two slots are nonconsecutive. After the exchange, all junctions incident with either slot are good, and all other junctions are unchanged. The number of bad junctions strictly decreases, so after finitely many exchanges every junction is a connector pair.
\end{proof}

Concatenate the blocks in the resulting order without identifying any positions. Every word contains an ordinary block and hence has length at least two. Every position is covered by exactly one distant or prescribed pair, and each such pair occurs just once. All other adjacent pairs are connector pairs, each of which occurs under at least \(8H\) distinct labels by Lemma~\ref{lem:connector-placement}. This proves (W1). Within a designated clique all pairs are prescribed, so neither the junctions nor the middle pairs of four-letter blocks introduce any new internal labels. Lemma~\ref{lem:cliques}(ii) now gives (W2).


\begin{lemma}\label{lem:sumset}
Let \(q\) be an odd prime, and let \(L\subseteq\FF_q\) with \(|L|=\ell\ge1\). For any set \(R\subseteq\FF_q\) of forbidden differences,
\begin{equation}
|\{u+v:u,v\in L,\;u-v\notin R\}|\ge\min\{q,\;2\ell-1-2|R|\}.
\label{eq:sumset}
\end{equation}
\end{lemma}
\begin{proof}
This is the case of equal summand sets in Guo and Sun \cite{guo2009}. Here we gives a polynomial proof of the case we need.
Put \(a=|R|\), \(C=\{u+v:u,v\in L,\;u-v\notin R\}\) and \(d=|C|\). If \(2\ell>q+a\), then for each \(b\in\FF_q\) the intersection \(L\cap(b-L)\) contains more than \(a\) elements \(u\). Since \(q\) is an odd prime, the values \(2u-b\) are distinct. At least one of them lies outside \(R\), so \(b\in C\). In this case \(C=\FF_q\).

Now assume \(2\ell\le q+a\). Suppose for a contradiction that \(d\le2\ell-2-2a\), and consider the polynomial
\[
P(X,Y)=\prod_{b\in C}(X+Y-b)\prod_{s\in R}(X-Y-s).
\]
It vanishes on \(L\times L\), has total degree \(w=d+a\le2\ell-2-a\le q-2\) and has highest-degree homogeneous part
\[
(X+Y)^d(X-Y)^a.
\]
Every coefficient of \(X^jY^{w-j}\) with \(j<\ell\) and \(w-j<\ell\) must vanish. Indeed, reduce separately in \(X\) and \(Y\) modulo the monic polynomial \(\prod_{u\in L}(Z-u)\). Each reduction of a power strictly lowers the total degree, so it cannot change the coefficients of these highest-degree terms. The remainder still vanishes on the grid and has degree less than \(\ell\) in each variable. Applying the root bound in one variable at a time shows that the remainder is identically zero.

If \(w<\ell\), the entire highest-degree part vanishes, a contradiction. Otherwise at least \(2\ell-1-w\ge a+1\) coefficients vanish. It follows that
\[
f(Z)=(Z+1)^d(Z-1)^a
\]
has at most \(w+1-(a+1)=d\) nonzero terms. If \(d=0\), this contradicts \(f\ne0\). If \(d\ge1\), write
\[
f(Z)=\sum_{j=1}^{s}b_jZ^{e_j}
\]
with \(1\le s\le d\), \(b_j\ne0\) and distinct exponents. Since \(-1\) is a root of \(f\) of multiplicity \(d\), applying the operator \(Z\,d/dZ\) a total of \(k\) times and evaluating at \(-1\) gives, for \(0\le k<s\),
\[
\sum_{j=1}^{s}e_j^k b_j(-1)^{e_j}=0.
\]
The exponents lie in \([0,w]\) and \(w<q\), so they remain distinct in \(\FF_q\). The corresponding Vandermonde matrix is invertible, forcing every \(b_j=0\), a contradiction. 
\end{proof}

\begin{proposition}\label{prop:expansion}
The family of words constructed in Section~4 satisfies (W3).
\end{proposition}

\begin{proof}
Take a nonempty set \(L\subseteq Y\) and put \(\ell=|L|\). The label of a distant pair is its sum, whereas each connector pair supplies at least \(8H\) labels.

\vspace{2mm}\noindent{\bf Case 1.} \(\ell\ge6H\)

Take \(R=\{-H,\ldots,H\}\) in \eqref{eq:sumset}. All remaining pairs are distant, so
\begin{equation}
|A(L)|\ge\min\{q,\;2\ell-4H-3\}.
\end{equation}
If \(\ell\le m/2\), then \(3\ell/4\ge4H+3\) and \(5\ell/4\le5m/8<q\), giving the second line of \eqref{eq:expansion}. If \(\ell>m/2\), then \(\ell\ge n+4H+3\), so the right-hand side is at least \(\min\{q,\ell+n\}\). This gives the last two lines.

\vspace{2mm}\noindent{\bf Case 2.} \(\ell<6H\). 

If \(L\) contains a connector pair, then \(|A(L)|\ge8H>5\ell/4\). Assume henceforth that there is no connector pair. Consider the subgraph \(F[L]\) induced by \(L\) in the graph \(F\) of prescribed pairs. The distinct outer ends of two consecutive prescribed edges have distance at most \(2B<H\). If they were nonadjacent, they would form a connector pair, a contradiction. Thus each component of \(F[L]\) is a clique. By Lemma~\ref{lem:cliques}, every nontrivial component lies in a designated clique, and all pairs between distinct components are distant.

Suppose first that there is only one component. The claim is immediate for \(\ell=1\). Otherwise \(L\) lies in a designated clique and uses exactly \(\ell-1\) labels internally. Since designated cliques have size at most \(41\), when \(\ell=41\) the set \(L\) is the entire designated clique, precisely the exceptional case.

Now suppose there are \(a\ge2\) components \(C_1,\dots,C_a\). Let \(C_1\) be a largest component and put \(s=|C_1|\). We distinguish two cases.

\vspace{2mm}\noindent {\bf (i)}  \(s\le2\). 

The number \(f_L\) of prescribed pairs in \(L\) is at most \(\lfloor\ell/2\rfloor\). First take \(R=\{0\}\) in \eqref{eq:sumset}, and then subtract the number of sums that prescribed pairs could supply. This gives
\begin{equation}
|A(L)|\ge2\ell-3-f_L\ge2\ell-3-\left\lfloor\frac{\ell}{2}\right\rfloor.
\label{eq:case-l}
\end{equation}
For \(\ell\ge3\) this is at least \(\ell-1\), and for \(\ell\ge41\) it is at least \(5\ell/4\). If \(\ell=2\), the two vertices lie in different components and their distant pair supplies one label.

\vspace{2mm}\noindent {\bf (ii)} \(s\ge3\). 

For \(j\ge2\), the sumset \(C_1+C_j\) consists entirely of labels of distant pairs and has size at least \(s+|C_j|-1\). Indeed, we can lift each clique to an interval of integers of length \(B\), and the same holds for a singleton component. Fix the least element of the second clique and increase the first summand through the first clique. Then fix the greatest element of the first clique and increase the second summand through the remaining elements of the second clique. The sums strictly increase and span an interval of length less than \(2B<q\), so they remain distinct modulo \(q\).

These sumsets are pairwise disjoint for distinct \(j\). Otherwise the difference of two letters from different components would equal a difference of two letters in \(C_1\), giving circular distance at most \(B\) for a distant pair. Each sumset lies in a circular interval of length at most \(2B\). In contrast, the \(s-1\) internal labels of \(C_1\) belong to one set \(D(x)\) and have pairwise distances greater than \(p/3>2B\). Hence each sumset overlaps the internal labels in at most one element. Combining these bounds yields
\begin{equation}
|A(L)|\ge s-1+\sum_{j=2}^{a}(s+|C_j|-2)
=\ell-1+(s-2)(a-1).
\label{eq:small-large}
\end{equation}
For \(\ell\ge41\), the right-hand side of \eqref{eq:small-large} is at least \(5\ell/4\). Indeed, since \(\ell\le sa\), it suffices to prove
\[
4(s-2)(a-1)\ge sa+4.
\]
The left-hand side minus the right-hand side is
\[
3sa-4s-8a+4.
\]
If \(s\ge6\), this is nonnegative already at \(a=2\) and increases with \(a\). If \(3\le s\le5\), then \(a\ge9\). At \(s=3\), \(a=9\) the difference is \(1\), and thereafter it increases in each variable. This proves the proposition.
\end{proof}

\begin{proof}[Proof of Theorem~\ref{thm:main}]
Lemmas~\ref{lem:cliques}--\ref{lem:concatenate} and Proposition~\ref{prop:expansion} establish Lemma~\ref{lem:words}. Construct the graph from this family of words as in Section~3.1. Every path vertex has degree exactly \(3\), and Proposition~\ref{prop:tough} gives \(\tau(G)=1\). By Section~4, each edge \(e\) has a witness \(W_e\) satisfying \eqref{eq:witness}. Consequently
\[
\tau(G-e)\le\frac{|W_e|}{|W_e|+1}<1.
\]
All choices are made from finite sets. To specify the construction uniquely, we may fix total orders in advance and always take the first admissible choice.
\end{proof}

\begin{corollary}\label{cor:properties}
Every graph in this family is nonregular and non-Hamiltonian, has no simplicial vertex, and contains an induced \(K_1\cup K_{1,3}\).
\end{corollary}

\begin{proof}
The path vertices have degree \(3\), whereas vertices of \(X\) have degree at least \(40\). Suppose there were a Hamiltonian cycle. Since \(T\) is independent, deleting its \(t\) vertices from the cycle would leave exactly \(t\) nonempty path segments. As \(G-T\) has exactly \(t\) components, each original path would have to form one entire segment. The endpoints of the \(q\) ordinary paths would then require \(2q\) cycle edges to \(X\), whereas the total degree of \(X\) on the cycle is only \(2n<2q\), a contradiction.

Each path endpoint has two nonadjacent hub neighbours, and each internal vertex has two nonadjacent path neighbours. Every hub has neighbours on different paths, so no hub is simplicial either. Choose any \(x\in X\) and three of its endpoint neighbours on distinct ordinary paths. These four vertices induce a claw. Any \(y\in Y\) is nonadjacent to all four, giving the required induced subgraph. Thus neither of the sufficient conditions in \cite{Cao2026, Gao2026} holds in our construction.
\end{proof}

\section{Tight cuts and proof of Theorem 1.2}

Fix the family of words constructed in Section~4 and the corresponding graph \(G\). This section classifies the sets \(T\setminus S\); it does not assert that a given set of surviving hubs determines a unique tight cut. We retain the notation \(U,L,Z,\ell,z,b,z_0,J\) from Section~3.

\begin{theorem}\label{thm:surviving}
As \(S\) ranges over the nontrivial tight cuts of \(G\), the sets \(U=T\setminus S\) are precisely those of the following three types:
\begin{enumerate}[label=(\Roman*),leftmargin=2.5em]
\item \(U=\emptyset\);
\item \(U=L\subseteq Y\), where \(1\le\ell\le41\) and \(|A(L)|=\ell-1\);
\item \(U=\{x\}\cup L_{x,j}\), where \(x\in X\) and \(j\in D(x)\).
\end{enumerate}
In (I), the possible sets \(S\setminus T\) are exactly those obtained by choosing pairwise nonadjacent internal vertices on each path. In (II) and (III), we necessarily have \(|J|=\ell-1+z\) and
\begin{equation}
b_{\mathrm{all}}=b,\qquad
a(Q_1)+a(Q_2)=b+1,\qquad
a(P_i)=\ind_{\{i\in J\}}.
\label{eq:equality-hubs}
\end{equation}
\end{theorem}

\begin{proof}
We first prove necessity. If \(\ell=0\), then
\[
10z\le\sum_P a(P)=z+b_{\mathrm{all}}\le2z,
\]
so \(z=0\). There are no attached segments. By \eqref{eq:count-path}, tightness holds precisely when no path loses an endpoint or two consecutive vertices. This gives (I).

Suppose \(\ell>0\). Tightness and \eqref{eq:count-path}--\eqref{eq:ordinary-bound} require
\begin{equation}
M\le\ell-1+z+z_0.
\label{eq:tight-bound}
\end{equation}
Cases~2 and~3 of Proposition~\ref{prop:tough} give the strict reverse inequality, ruling out \(42\le\ell\le m-2\). We first deal with the two upper boundary values.

\paragraph{Boundary cases \(\ell=m-1,m\).}
Since \(|A(L)|=q\), inequality \eqref{eq:tight-bound} gives
\[
n-z+9z_0\le\ell-m+1.
\]
Thus \(z_0=0\) and at most one hub is deleted. Observe that if each endpoint of an original path has a neighbour in \(U\), then \(a(P)=1\) forces the entire path to survive. Indeed, deleting both endpoints contributes two. Deleting just one endpoint and retaining the other also contributes at least two. Retaining both endpoints but deleting an internal vertex creates at least two attached segments. Here every endpoint originally has two hub neighbours, so this observation applies to all paths.

If exactly one hub is deleted, then \(\ell+z=q+1\). When \(b\ge2\), the ordinary and special paths together contribute at least \(q+b+2\), exceeding the \(q+b+1\) required for tightness. When \(b=1\), equality requires every path to contribute \(1\). All paths then survive intact, giving \(|S|=1\), a contradiction.

If all hubs survive, then \(G-S\) is connected when \(b=1\). When \(b\ge2\), the stronger bound in Lemma~\ref{lem:special-paths} forces the total contribution of the ordinary paths to be at most \(q\). Each contributes at least \(1\), so every ordinary path survives intact. Any two letters have a common distant neighbour, since two circular intervals of radius \(H\) cover at most \(4H+2<m\) points in total. Every distant pair occurs on an ordinary path. Hence all letters lie in one component, contradicting \(b\ge2\).

\paragraph{Small sets \(1\le\ell\le41\).}
In Case~1 of Proposition~\ref{prop:tough}, both \(z\ge2\) and \(z=z_0=1\) give strict inequalities. Thus \(z_0=0\) and \(z\le1\). If \(z=0\), then \eqref{eq:tight-bound} and \(|A(L)|\ge\ell-1\) give (II). If \(Z=\{x\}\), then
\[
40\le d_x\le|A(L)\cup D(x)|\le\ell\le41.
\]
When \(\ell=41\), \eqref{eq:expansion} forces \(L=L_{x',j}\) to be a designated \(41\)-vertex clique. If \(x'\ne x\), then \eqref{eq:designated} and Lemma~\ref{lem:endpoint} give a union of size at least \(79\), a contradiction. Hence \(x'=x\).

When \(\ell=40\), we must have \(d_x=40\) and \(A(L)\subseteq D(x)\). The set \(L\) contains no connector pair. Suppose \(F[L]\) has distinct components, one containing two vertices \(u,v\) and another containing \(w\). The sums \(u+w\), \(v+w\) of these distant pairs would be distinct labels of \(D(x)\) at distance at most \(B\), contradicting Lemma~\ref{lem:endpoint}. If all vertices are isolated, \eqref{eq:sumset} with only the difference zero forbidden gives at least \(77\) labels, again impossible. Thus \(L\) lies in some designated clique \(L_{x',j}\). Its \(39\) internal labels belong to both \(D(x)\) and \(D(x')\), so \(x=x'\). Since \(d_x=40\), the set \(L\) is the whole clique. Both cases give (III).

For both types of nonempty \(U\), we have \(|J|=\ell-1+z\). Every ordinary path with label in \(J\) contributes at least \(1\), and the special paths together contribute at least \(b+1\). These lower bounds already sum to the total required by \eqref{eq:count-path}. Hence equality holds term by term, giving \eqref{eq:equality-hubs}.

\paragraph{Sufficiency.}
Type (I) has already been proved. For any specified \(U\) of type (II) or (III), mark the positions adjacent to \(U\) in the original graph and use the definition of activity from Section~4. The active paths are the two special paths and the ordinary paths with labels in \(J\), a total of \(2+|J|=|U|+1\) paths. Together with \(U\) they form a connected subgraph: each special path meets all of \(L\), and in type (III) there are also \(d_x-1\) ordinary paths meeting both \(x\) and \(L\). Delete \(T\setminus U\) and all marked vertices on inactive paths. The latter are pairwise nonadjacent internal vertices. Each active path contributes \(1\) and every other path contributes \(0\), so \eqref{eq:count-path} gives tightness. Since \(|U|\le42\), we clearly have \(|S|\ge2\).
\end{proof}

\begin{proposition}[Explicit description of type II]\label{prop:typeII}
Singletons, private pairs and all nonempty subsets of a single designated clique satisfy (II). The only other possibilities are the following two, and the conditions listed are sufficient in each case.
\begin{enumerate}[label=(\alph*)]
\item \(L=\{u,v,w\}\), where \(\{u,v\}\) is a prescribed pair, \(w\) forms a distant pair with each of the other two vertices, and the label of the prescribed pair is one of \(u+w\), \(v+w\).
\item \(L\) consists of two disjoint prescribed pairs. All four cross pairs are distant, their sums take exactly three distinct values, and both prescribed labels are among those three values.
\end{enumerate}
\end{proposition}

\begin{proof}
The set \(L\) contains no connector pair. If \(F[L]\) has several components and the largest has size at least \(3\), then \eqref{eq:small-large} gives a lower bound strictly greater than \(\ell-1\). If all components have size at most two, \eqref{eq:case-l} gives \(\ell-2\le f_L\le\lfloor\ell/2\rfloor\). For \(\ell\ge3\), only \((\ell,f_L)=(3,1),(4,2)\) remain. The first case has two distinct cross sums; the second has at least three by the two-clique sumset argument of Section~6. Requiring exactly \(\ell-1\) labels in total gives the stated conditions. Conversely, direct counting verifies (II) in every listed case.
\end{proof}

\begin{corollary}\label{cor:connectivity}
The set \(T\) is the unique nontrivial tight cut of minimum cardinality, and \(\kappa(G)=3\).
\end{corollary}

\begin{proof}
Suppose \(U\ne\emptyset\). By \eqref{eq:equality-hubs}, if \(i\notin J\), then \(a(P_i)=0\), so every vertex on this path adjacent to \(U\) must be deleted. Each \(y\in L\) has at least \(m-1-2H\) distant neighbours, giving pairwise distinct sum labels. At most \(|J|\le41\) of these labels belong to \(J\). The internal vertices that must be deleted for distinct letters \(y\) are distinct, since every internal vertex has only one hub neighbour. Consequently,
\begin{equation}
|S|\ge t-z-\ell+\ell(m-1-2H-41)
=t-z+\ell(m-2H-43)>t.
\label{eq:size-lower}
\end{equation}
If \(U=\emptyset\), then \(S\supseteq T\), with size \(t\) precisely when \(S=T\). In a 1-tough graph every two-vertex cut is tight. Since \(t>2\), no such cut exists here. There is no cut vertex either, and there are vertices of degree three. Thus \(\kappa(G)=3\).
\end{proof}

In these graphs the smallest vertex cut and the smallest nontrivial tight cut differ greatly in size. The former need only disconnect the graph; the latter must also produce as many components as there are deleted vertices.


By Corollary~\ref{cor:connectivity}, the graph remains 2-connected after deletion of any one vertex and therefore has no bridge after such a deletion. Thus every witness in \eqref{eq:witness} is a nontrivial tight cut. Fix a witness \(S\). In this section, a \emph{marked vertex} is a path vertex adjacent to \(U\) in the original graph \(G\), including any such vertex subsequently deleted by \(S\). This differs from the construction of \(W_e\), where we deleted the edge before marking vertices.

\begin{lemma}\label{lem:contributing-one}
Suppose \(U\ne\emptyset\). Then the following statements hold.
\begin{enumerate}[label=(\roman*),leftmargin=2em]
\item If \(a(P)=1\) and there is an attached segment, that segment is unique, no endpoint is deleted, and no path edge has both ends deleted. If an ordinary path contributing one has both a marked endpoint and two consecutive marked internal vertices, the marked endpoint survives and lies in the same attached segment as at least one marked internal vertex.
\item If \(\ell\ge2\) and \(a(Q_j)=1\), then either the unique attached segment meets all of \(L\), or there is no attached segment and \(L\) consists precisely of the two letters adjacent to the same deleted endpoint.
\item We have \(b\le2\). If \(b=1\) and \(\ell\ge2\), at least one special path has a segment meeting all of \(L\). If \(b=2\), then \(\ell=2\). If \(\ell\ge3\), each special path has a segment meeting all of \(L\).
\end{enumerate}
\end{lemma}

\begin{proof}
Part (i) follows directly from \(h_P+j_P+d_P=1\): in the absence of an attached segment, deleting a marked endpoint and deleting two consecutive marked internal vertices would each contribute one.

For (ii), if there is an attached segment, then for every letter either its endpoint or at least one of its two consecutive positions must survive. If there is no attached segment, each letter outside \(B_j\) requires an edge with both ends deleted, and each letter in \(B_j\) requires the corresponding endpoint to be deleted. At least two letters can contribute just one in total only if they share a deleted endpoint.

By \eqref{eq:special-bound} and \eqref{eq:equality-hubs}, \(2b-\lfloor b/2\rfloor\le b+1\), so \(b\le2\). Each special path contributes at least \(1\). When \(b=1\), both contribute \(1\). Since \(B_1,B_2\) are disjoint, the exception in (ii) cannot occur on both paths. When \(b=2\), one path contributes \(1\) and the other \(2\). The former cannot connect all the letters, so it must be the shared-endpoint exception.
\end{proof}

\begin{proposition}\label{prop:endpoint-witness}
Let \(e=xv\), where \(v\) is an endpoint of \(P_i\) and \(x\in E_i\). Every witness \(S\) for this edge satisfies
\begin{equation}
T\setminus S=\{x\}\cup L_{x,i},\qquad W_e\subseteq S.
\end{equation}
\end{proposition}

\begin{proof}
Both \(x,v\) must survive. By Theorem~\ref{thm:surviving}, the only possibility is \(U=\{x\}\cup L_{x,j}\) for some \(j\in D(x)\), and \(J=D(x)\). For every \(k\in D(x)\setminus\{j\}\), the corresponding path has both a marked endpoint and two consecutive marked internal vertices. By \eqref{eq:equality-hubs} and Lemma~\ref{lem:contributing-one}(i), a segment of \(P_k-S\) meets both \(x\) and \(L_{x,j}\).

If \(i\ne j\), we can follow this segment of \(P_i-S\) from \(v\) and reach a letter in \(L_{x,j}\). Choose any \(k\in D(x)\setminus\{i,j\}\), which is possible since \(d_x\ge40\). By Lemma~\ref{lem:contributing-one}(iii), we can use a special path to reach a letter met by \(P_k\), then follow the corresponding segment of \(P_k-S\) back to \(x\). This gives a route avoiding \(e\), contradicting the fact that \(e\) is a bridge. Hence \(j=i\).

Now the segment containing \(v\) is the only attached segment of \(P_i\). If any marked internal vertex survived, it would lie in the same segment as \(v\), again giving a route back to \(x\) as above. Thus every marked internal vertex of \(P_i\) is deleted. For \(k\notin D(x)\), \eqref{eq:equality-hubs} also forces all marked internal vertices of \(P_k\) to be deleted. Together with \(T\setminus U\), these vertices form exactly the set \(W_e\) in \eqref{eq:witness-set}.
\end{proof}

Consequently, for these edges the canonical witness is also the least witness under inclusion. Conversely, every nontrivial tight cut containing \(W_e\) and retaining \(x,v\) is a witness, since deleting further vertices cannot create a new route around the edge.

\begin{proposition}\label{prop:internal-witness}
Let \(e=yv\), where \(v\) is an internal vertex of \(P_i\). Write \(y'\) for the letter at the other position of the private pair covering \(v\). Every witness satisfies \(U=L\supseteq\{y,y'\}\), and this pair of consecutive positions gives the only hit on \(L\) along \(P_i\). The unique witness of minimum cardinality is \(W_e\).
\end{proposition}

\begin{proof}
Since \(y,v\) survive, \eqref{eq:equality-hubs} gives \(i\in J\) and \(a(P_i)=1\). If \(Z=\{x\}\), then \(L=L_{x,j}\) and \(i\in D(x)\). The marked endpoint of this path lies in the unique attached segment together with \(v\). Choose \(k\in D(x)\setminus\{i,j\}\). A segment of \(P_k-S\) and a special path connect \(x\) to \(y\), giving a route around \(e\). Thus \(Z=\emptyset\), \(i\in A(L)\) and \(\ell\ge2\).

No marked vertex other than \(v\) can survive on \(P_i\). Otherwise it would lie in the same attached segment as \(v\). If both vertices were adjacent to \(y\), there would be a route around the edge. If they were adjacent to different letters and \(b=1\), a special path would connect the two letters by Lemma~\ref{lem:contributing-one}(iii), again giving such a route. If \(b=2\), then \(\ell=2\), and the segment itself would already connect all the letters, a contradiction.

Since there is an attached segment, no edge of \(P_i\) has both ends deleted. Thus every pair of consecutive marked positions must contain \(v\). Moreover, \(|A(L)|=\ell-1\le40\) rules out connector pairs. Hence there is exactly one such hit, namely the private pair covering \(v\). In particular, \(y'\in L\).

If \(\ell=2\), then \(L=\{y,y'\}\) and \(J=\{i\}\). Every marked internal vertex on every other ordinary path must be deleted. Together with the marked internal vertices of \(P_i\) other than \(v\) and the hubs in \(T\setminus U\), this gives \(W_e\subseteq S\). If \(\ell\ge3\), then \eqref{eq:size-lower} gives \(|S|>t+2m\). Each letter occurs at most \(m-1\) times across all ordinary words, since each occurrence uses a different private pair. Hence
\[
|W_e|\le t-2+2(m-1)-1<t+2m.
\]
The only witness of minimum cardinality is therefore \(W_e\).
\end{proof}

Conversely, suppose \(L\) satisfies Theorem~\ref{thm:surviving}(II), contains \(y,y'\), and has just the specified hit on \(P_i\). Retain \(U=L\) in \(G-e\). The active paths are the two special paths and the ordinary paths with labels in \(A(L)\setminus\{i\}\), a total of \(2+(\ell-2)=\ell\) paths. Together with \(U\) they form a connected subgraph. Lemma~\ref{lem:witness} gives a witness. Thus these conditions also characterise all possible sets of surviving hubs for this type of edge.

\begin{proposition}\label{prop:special-witness}
For every hub edge on a special path and every path edge, \(W_e\) is the unique witness of minimum cardinality.
\end{proposition}

\begin{proof}
Consider a hub edge \(e=yv\) on \(Q_j\). If \(\ell\ge2\), then \eqref{eq:size-lower} gives \(|S|>t+m\). In contrast, \(W_e\) deletes just \(t-1\) hubs, all positions occupied by \(y\) in ordinary words, and at most one other position occupied by \(y\) on the special path in question. Hence \(|W_e|\le t+m-1\). If \(\ell=1\), Theorem~\ref{thm:surviving} gives \(U=\{y\}\) and \(J=\emptyset\), so every position occupied by \(y\) in an ordinary word must be deleted. If \(v\) is internal, the other consecutive position adjacent to \(y\) must also be deleted, since otherwise a triangle would give a route around \(e\). Thus \(W_e\subseteq S\).

For an edge of a path itself, \(T\) is a witness. Its uniqueness as a witness of minimum cardinality follows from Corollary~\ref{cor:connectivity}.
\end{proof}

\begin{remark}[The two-letter exception]\label{rem:two-letter}
Consider a hub edge \(e=yv\) on \(Q_j\). If a witness retains at least two letters, then necessarily \(U=\{y,y'\}\), where the two letters form a private pair and share an endpoint of the other special path \(Q_{3-j}\) as a neighbour. Indeed, when \(b=1\), the path \(Q_j\) has an attached segment and contributes \(1\), so its attached segment connects all of \(L\). If the other special path also connected all of \(L\), we could bypass \(e\) via another letter. By Lemma~\ref{lem:contributing-one}(ii), the shared endpoint on the other path must therefore be deleted. When \(b=2\), the path contributing \(1\) must likewise lose a shared endpoint. It cannot be \(Q_j\), since \(v\) survives there. In both cases \(\ell=2\). Theorem~\ref{thm:surviving} gives \(Z=\emptyset\) and \(|A(L)|=1\), so the two letters form a private pair.

Every two-element set satisfying these conditions realises the exception. Delete \(T\setminus U\), the shared endpoint of \(Q_{3-j}\), and the other position of \(y\) next to \(v\) on \(Q_j\). Since \(B_1,B_2\) are disjoint, both \(y,y'\) occur at repeated internal positions on \(Q_j\). Among all marked positions of the ordinary words, retain only the position of \(y'\) in the unique occurrence of the private pair. The ordinary paths contribute \(1\) in total, and \(Q_{3-j}\) contributes \(1\). On \(Q_j\), if \(v\) lies in the same segment as the two consecutive positions of \(y'\), then \(b=1\); otherwise \(b=2\). Its contribution is exactly \(b\). Thus \eqref{eq:count-path} gives tightness. The only remaining neighbour of \(y\) is \(v\), so \(e\) is a bridge.
\end{remark}

\begin{proof}[Proof of Theorem~\ref{thm:structure}]
Corollary~\ref{cor:connectivity} gives \(\kappa(G)=3\) and the uniqueness of \(T\) as a smallest nontrivial tight cut. Propositions~\ref{prop:endpoint-witness}--\ref{prop:special-witness} establish the uniqueness of the minimum-cardinality witness. The graph \(G-e\) is connected, and for a nonempty set \(S\) we have \(c((G-e)-S)>|S|\) if and only if \(S\) is a witness. In this case the ratio is \(|S|/(|S|+1)\), which increases strictly with \(|S|\). Thus the minimum is attained precisely at \(W_e\). Since \(|W_e|\ge t\), this proves \eqref{eq:exact-toughness}. For each path edge, \(T\) is a witness. A witness for a hub edge must retain at least one hub, so \eqref{eq:size-lower} makes the lower bound strict.
\end{proof}

Let \(N_k(L)\) count the positions in \(w_k\) whose letters belong to \(L\), and let \(N(L)=\sum_{k\in I}N_k(L)\). Counting the vertices in \eqref{eq:witness-set} directly gives Table~\ref{tab:witness-size}, where \(y'\) is as in Proposition~\ref{prop:internal-witness} and \(I_{x,i}=I\setminus(D(x)\setminus\{i\})\).

\begin{table}[htbp]
\centering
\caption{Minimum witness size by edge type}
\label{tab:witness-size}
\begin{tabular}{@{}p{8.0cm}p{7.6cm}@{}}
\toprule
Edge type & Cardinality of a smallest witness\\
\midrule
Edge of a path & \(t\)\\
Endpoint of a special path joined to \(y\) & \(t-1+N(\{y\})\)\\
Internal vertex of a special path joined to \(y\) & \(t+N(\{y\})\)\\
Internal vertex of an ordinary path joined to \(y\) & \(t-3+N(\{y,y'\})\)\\
Endpoint of an ordinary path \(P_i\) joined to \(x\) & \(t-1-d_x+\displaystyle\sum_{k\in I_{x,i}}N_k(L_{x,i})\)\\
\bottomrule
\end{tabular}
\end{table}

\section{Concluding remarks}

The construction treats minimum degree and edge minimality separately. Local adjacency rules give every path vertex degree \(3\). For each hub edge, an equality of label sets for a particular set of hubs makes that edge indispensable. For other sets of hubs, expansion inequalities keep the toughness at least \(1\). Both requirements can hold for the same family of finite words. Thus edge minimality alone does not force a vertex of degree two.

The structure theorem also shows that every edge \(e\) of every graph in the family satisfies
\[
0<1-\tau(G_q-e)\le\frac1{q+3}.
\]
In other words, even when every edge is indispensable, the drop in toughness caused by deleting one edge can be made arbitrarily small, uniformly over all edges. Our parameters ensure that all steps of the construction are feasible; they do not determine the smallest order of a counterexample. Two natural questions remain: can one find a smaller construction, and how large can the minimum degree be?

\vspace{3mm}\noindent{\bf Declaration of generative AI use}

\vspace{2mm} The authors used ChatGPT (OpenAI) to assist in developing the mathematical
arguments and in drafting and editing the manuscript. The authors are responsible for the content of the manuscript.

\end{document}